\documentclass[10pt, a4paper, reqno, english]{amsart}
\pdfoutput=1
\usepackage{amsfonts, amsthm, amsmath, amssymb, mathrsfs}

\usepackage[utf8]{inputenc}
\usepackage{lmodern}
\usepackage{array}
\usepackage[margin=3.5cm]{geometry}
\usepackage{enumitem}
\usepackage[draft=false,hidelinks]{hyperref}
\usepackage{graphics}
\usepackage{dsfont}
\usepackage{tikz}
\usetikzlibrary{shapes.geometric}

\usepackage{booktabs}
\usepackage{caption}
\usepackage[all]{xy}

\theoremstyle{plain}
\newtheorem{theorem}{Theorem}[section]

\newtheorem{lemma}[theorem]{Lemma}
\newtheorem{corollary}[theorem]{Corollary}

\theoremstyle{definition}

\newtheorem*{xremark}{Remark}
\newtheorem*{xnotation}{Notation}

\numberwithin{equation}{section}

\makeatletter
\@namedef{subjclassname@2020}{\textup{2020} Mathematics Subject Classification}
\makeatother

\begin{document}

\title[The quadratic Waring--Goldbach problem with Piatetski--Shapiro primes of mixed types]{The quadratic Waring--Goldbach problem with Piatetski--Shapiro primes of mixed types}

\author{Kaijie Li}
\address{Institute of Mathematics, Henan Academy of Sciences, Zhengzhou, Henan 450046, P. R. China; Department of Mathematics and Statistics, North China University of Water Resources and Electric Power, Jinshui E Road, Zhengzhou, Henan 450046, P. R. China}
\email{lkjshw@163.com}
\author{Feng Zhao*}
\address{Department of Mathematics and Statistics, North China University of Water Resources and Electric Power, Jinshui E Road, Zhengzhou, Henan 450046, P. R. China; Institute of Mathematics, Henan Academy of Sciences, Zhengzhou, Henan 450046, P. R. China.}
\email{zhaoxiaodong@hnas.ac.cn}


\date{}

\thanks{*corresponding author}
\setcounter{tocdepth}{1}

\begin{abstract}
We study representations of integers as sums of squares of Piatetski--Shapiro primes with independently prescribed parameters. Let $s\geq5$ and $75/82<\gamma_i\leq1$ for $1\leq i\leq s$. Under the condition
$$\sum_{i=1}^s\gamma_i>\frac{2s+4}{3},$$
we establish asymptotic formulae for both weighted and unweighted representation functions. In particular, every sufficiently large integer $n\equiv5\pmod{24}$ can be represented as a sum of five squares of Piatetski--Shapiro primes whenever $\gamma_i>14/15$ for all $1\leq i\leq5$. We also obtain power-saving estimates for exceptional sets without the condition on the sum of the parameters.
\end{abstract}

\maketitle
\tableofcontents

\section{Introduction}
The Waring–Goldbach problem concerns the representation of sufficiently large integers as sums of a fixed number of powers of prime numbers. More precisely, for fixed positive integers $k$ and $s$, we seek to represent every sufficiently large integer $n$ in the form
$$
n=p_1^k+p_2^k+\cdots+p_s^k,
$$
where $p_1,\ldots,p_s$ are prime numbers. The Hardy--Littlewood circle method suggests that, provided
$s$ is sufficiently large relative to $k$ and the necessary
local conditions are satisfied, the number $R_{k,s}(n)$ of
ordered representations admits the asymptotic formula
$$R_{k,s}(n)\sim k^s \mathfrak{S}_{k,s}(n)\frac{\Gamma(1+1/k)^s}{\Gamma(s/k)}\frac{n^{s/k-1}}{(\log n)^s},$$
where $\mathfrak S_{k,s}(n)$ denotes the singular series. A fundamental contribution to this problem was made by Hua \cite{Hua1938, Hua1965}, who established the general bound $H(k)\leq 2^k+1$, where $H(k)$ denotes the least number of prime variables required to represent every sufficiently large admissible integer as a sum of $k$-th powers of primes.

A natural question is whether such representation results remain valid when the prime variables are restricted to a sparse arithmetic sequence. One important example is provided by the Piatetski–Shapiro sequences. For a fixed real number $0<\gamma<1$, define

$$
\mathcal N_\gamma
=
\{\lfloor m^{1/\gamma}\rfloor:m\in\mathbb N^+\},
$$
and let
$$
\mathcal P_\gamma
=
\mathcal N_\gamma\cap\mathcal P,
$$
where $\mathcal P$ denotes the set of all prime numbers. The elements of $\mathcal P_\gamma$ are called Piatetski–Shapiro primes of type $\gamma$. For convenience, we also put
$\mathcal N_1=\mathbb N^+$ and $\mathcal P_1=\mathcal P$. In 1953, Piatetski–Shapiro \cite{PS1953} established that

$$
\pi_\gamma(x)
:=
\#\{p\leq x:p\in\mathcal P_\gamma\}
\sim\frac{x^\gamma}{\log x}
$$
for $11/12<\gamma<1$. This range has subsequently been extended through improvements in estimates for exponential sums; in particular, Rivat and Sargos \cite{RS2001} proved the asymptotic formula for
$$
\frac{2426}{2817}<\gamma<1.
$$
More recently, Guo, Guo and Lu \cite{GGL}
have announced a further extension to $5/6<\gamma<1$.

The additive properties of Piatetski–Shapiro primes have first been investigated extensively in linear problems. A typical example is the ternary Goldbach equation
$$
N=p_1+p_2+p_3,
$$
where the prime variables are required to belong to prescribed Piatetski–Shapiro sequences. Balog and Friedlander \cite{BF} initiated this direction by proving that every sufficiently large odd integer can be represented as a sum of three Piatetski–Shapiro primes when the common parameter satisfies $20/21<\gamma<1$. Their work was subsequently developed by Jia \cite{J1995}, Kumchev \cite{K1997}, Cui \cite{Cui2004}, and Li and Zhang \cite{LZ2018}, who obtained further results for related additive problems. In 2025, Sun, Du and Pan \cite{SDP2025} employed a transference principle to establish a version of Vinogradov's three-prime theorem with independently prescribed Piatetski–Shapiro prime variables. In particular, they proved that every sufficiently large odd integer is representable as the sum of three such primes when the corresponding parameters satisfy $\gamma_i\in(35/41,1)$, $1\leq i\leq3$. In 2026, Lu, Guo and Guo \cite{LGG2026} established an asymptotic formula for the number of such representations in the range $498/569<\gamma_i<1$ for $1\leq i\leq3$.

The corresponding quadratic problem is to investigate representations of integers as sums of squares of prime numbers. In the unrestricted setting, Hua \cite{Hua1938} proved that every sufficiently large integer satisfying
$$
n\equiv5\pmod{24}
$$
can be represented as
$$
n=p_1^2+p_2^2+p_3^2+p_4^2+p_5^2.
$$

The congruence condition reflects the local arithmetic restrictions arising from prime squares. This theorem is a fundamental result in the quadratic Waring–Goldbach problem and provides the natural framework for imposing additional restrictions on the prime variables.

In this setting, it is natural to ask whether Hua's theorem remains valid when the prime variables are required to belong to Piatetski–Shapiro sequences. This question was first studied by Zhai \cite{Zhai}, who obtained a five-variable representation theorem for a common parameter $\gamma>43/44$. Subsequently, Zhang and Zhai \cite{ZZ} improved the admissible range to $\gamma>249/256$. More recently, Gao, Li, Long and Zhang \cite{GLLZ} considered independently prescribed parameters and proved that every sufficiently large integer $n\equiv5\pmod{24}$ can be represented as a sum of five squares of Piatetski–Shapiro primes provided that $\gamma_i>28/29$ for all $1\leq i\leq5$. Related quadratic configurations involving Piatetski–Shapiro primes have also been investigated by Ren, Zhang and Zhang \cite{RZZ}. These works illustrate the increasing interest in quadratic additive problems over sparse prime sets. In this paper, we shall improve the result of Gao, Li, Long and Zhang \cite[Theorem 1.1]{GLLZ} and establish several related results. Before stating our main results, we introduce some notation. Define
\begin{align}
 r_{\gamma}(n)&=\sum_{\substack{p_1^2+\cdots+p_s^2=n\\p_i\in\mathcal{P}_{\gamma_i}}}1,
 \label{1.3}\\
 R_{\gamma}(n)&=\sum_{\substack{p_1^2+\cdots+p_s^2=n\\p_i\in\mathcal{P}_{\gamma_i}}}
 \prod_{i=1}^s\frac{p_i^{1-\gamma_i}\log p_i}{\gamma_i},\label{1.4}\\
 R_0(n)&=\sum_{p_1^2+\cdots+p_s^2=n}\prod_{i=1}^s\log p_i,
 \qquad
 U_{\gamma}(n)=\sum_{p_1^2+\cdots+p_s^2=n}\prod_{i=1}^s\gamma_i p_i^{\gamma_i-1}.
 \label{1.5}
\end{align}
Throughout this paper, $p$, with or without subscripts, always denotes a prime number. Let $s\geq5$ be an integer and write
$\boldsymbol{\gamma}=(\gamma_1,\ldots,\gamma_s), G=\sum_{i=1}^s\gamma_i.
$ Write $e(t)=\exp(2\pi it)$, $\varphi$ for Euler's totient, $\Gamma$ for Euler's gamma function. Let
\begin{align}
 C(q,a)&=\sum_{\substack{u\pmod q\\(u,q)=1}}e(au^2/q),\label{1.6}\\
 \mathfrak{S}(n)&=\sum_{q=1}^{\infty}\frac{1}{\varphi(q)^s}
 \sum_{\substack{a\pmod q\\(a,q)=1}}C(q,a)^s e(-an/q),\label{1.7}\\
 J_s&=\frac{\Gamma(3/2)^s}{\Gamma(s/2)},\qquad
 J(\gamma)=\frac{\prod_{i=1}^s\Gamma(1+\gamma_i/2)}{\Gamma(G/2)}.
 \label{1.8}
\end{align}
For $75/82<\gamma_i\leq1$, set
\begin{align}\label{1.9}
 \mathcal I=\{i:\gamma_i<1\},\qquad
 c_i=\frac{3\gamma_i-2}{4},\qquad
 H=\sum_{i=1}^s c_i=\frac{3G-2s}{4}.
\end{align}
When $\mathcal I\ne\varnothing$, define
\begin{align}\label{1.10}
 d_i^*=\frac{82\gamma_i-75}{261}\quad(i\in\mathcal{I}),\qquad
 d_* =\min_{i\in\mathcal{I}}d_i^*.
\end{align}
If also $H>1$, put
\begin{align}\label{1.11}
 \eta_*=
 \frac12\min_{i\in\mathcal{I}}
 d_i^*\min\left\{1,\frac{H-1}{c_i}\right\}.
\end{align}
We now state our main results.
\begin{theorem}\label{T1.1}
Suppose that
\begin{align}\label{1.12}
 \frac{75}{82}<\gamma_i\le1\quad(1\le i\le s),\qquad G>\frac{2s+4}{3}.
\end{align}
If $\mathcal{I}\neq \varnothing$, then, for every fixed $0<\eta<\eta_*$,
\begin{align}
 R_{\gamma}(n)&=R_0(n)+O(n^{s/2-1-\eta}),\label{1.13}\\
 r_{\gamma}(n)&=U_{\gamma}(n)+O(n^{G/2-1-\eta}).\label{1.14}
\end{align}
If $\mathcal{I}=\varnothing$, these comparisons are identities. In either case, for every fixed $A>0$,
\begin{align}
 R_{\gamma}(n)&=J_s\mathfrak{S}(n)n^{s/2-1}+O_A(n^{s/2-1}(\log n)^{-A}),\label{1.15}\\
 r_{\gamma}(n)&=2^s J(\gamma)\mathfrak{S}(n)\frac{n^{G/2-1}}{(\log n)^s}+O\left(\frac{n^{G/2-1}}{(\log n)^{s+1}}\right).\label{1.16}
\end{align}
The estimates hold uniformly for integers $n\geq3$, with constants depending on the fixed parameters $s,\gamma,\eta$ and, where applicable, $A$. Consequently, every sufficiently large $n\equiv s\pmod{24}$ admits such a representation.
\end{theorem}
\begin{corollary}\label{C1.2}
Every sufficiently large $n\equiv5\pmod{24}$ is a sum of five squares
$p_i^2$ with $p_i\in\mathcal{P}_{\gamma_i}$ whenever
\begin{align}\label{1.17}
 \frac{75}{82}<\gamma_i\leq1\quad(1\leq i\leq5),\qquad
 \gamma_1+\cdots+\gamma_5>\frac{14}{3}.
\end{align}
In particular, it suffices that each $\gamma_i>\frac{14}{15}$. For $s\ge6$,
only the separate conditions $\frac{75}{82}<\gamma_i\le1$ are needed in
Theorem \ref{T1.1}.
\end{corollary}
\begin{corollary}\label{C1.3}
In the five-variable problem with four Piatetski--Shapiro prime
variables and one ordinary prime variable, it suffices that
\[
 \frac{75}{82}<\gamma_i<1\quad(1\leq i\leq4),\qquad
 \sum_{i=1}^4\gamma_i>\frac{11}{3}.
\]
The common sufficient lower bound is $\frac{11}{12}$. With at most three
restricted variables and the remaining variables ordinary primes,
$\frac{75}{82}<\gamma_i<1$ for every restricted variable suffices.
\end{corollary}
\begin{xremark}
We shall establish \eqref{1.13} and \eqref{1.14} of Theorem \ref{T1.1} at the end of Section 5. The proof of Theorem \ref{T1.1} will be completed at the end of Section 6. Corollaries \ref{C1.2} and \ref{C1.3} follow directly from the theorem by specializing the parameters, and hence their proofs are omitted.
\end{xremark}

\begin{theorem}\label{T1.4}
Suppose that $\frac{75}{82}<\gamma_i\leq1$ for every $i$, and that
$\mathcal{I}\neq\varnothing$. For fixed
$0<\delta<d_*$ and $0<\tau<\delta/2$, the estimates
\begin{align}
 R_{\gamma}(n)&=R_0(n)+O(n^{s/2-1-\tau}),\label{1.19}\\
 r_{\gamma}(n)&=U_{\gamma}(n)+O(n^{G/2-1-\tau})\label{1.20}
\end{align}
hold with at most $O(N^{1-\delta+2\tau})$ exceptions among $N<n\leq2N$.
Consequently, \eqref{1.15} and \eqref{1.16} hold off this
exceptional set. Moreover,
\begin{align}\label{1.21}
 \#\{n\leq N:n\equiv s\pmod{24},\ r_{\gamma}(n)=0\}
 \ll_{s,\gamma,\delta}N^{1-\delta}.
\end{align}
\end{theorem}
\begin{corollary}\label{C1.5}
Let $s=5$ and $\gamma_1=\cdots=\gamma_5=\gamma$, where
$\frac{75}{82}<\gamma\leq\frac{14}{15}$. For every fixed
\[
 0<\delta<\frac{82\gamma-75}{261},\qquad 0<\tau<\delta/2,
\]
the two comparisons \eqref{1.19}--\eqref{1.20} hold with at most
\begin{equation}\label{1.22}
 O\left(N^{\,1-(\delta-2\tau)/(6(1-\gamma))}\right)
\end{equation}
exceptions among $N<n\le2N$. In addition,
\begin{equation}\label{1.23}
 \#\{n\le N:n\equiv5\pmod{24},\ r_{(\gamma,\ldots,\gamma)}(n)=0\}
 \ll_{\gamma,\delta}N^{\,1-\delta/(6(1-\gamma))}.
\end{equation}
Equivalently, for every fixed $\varepsilon>0$, the latter count is
\begin{equation}\label{1.24}
 \ll_{\gamma,\varepsilon}
 N^{1-\vartheta(\gamma)+\varepsilon},\qquad
 \vartheta(\gamma)=\frac{82\gamma-75}{1566(1-\gamma)}.
\end{equation}
\end{corollary}
\begin{xremark}
The proof of Theorem \ref{T1.4} will be completed at the end of Section 7.
Corollary \ref{C1.5} follows from the argument used in the proof of Theorem \ref{T1.4}. To establish \eqref{1.22}, it suffices to take $q=1/(3\gamma-2)$.
The proof of \eqref{1.23} proceeds along the same lines as that of \eqref{1.21}, while \eqref{1.24} follows from \eqref{1.23} by taking $\delta$ appropriately. We omit the details.
\end{xremark}
\begin{theorem}\label{T1.6}
Let $2/3<\gamma<1$, and let $a_t$ be complex coefficients with
$|a_t|\leq t^{1-\gamma}\mathbf1_{\mathcal{N}_\gamma}(t)$. For every fixed
\begin{align}\label{1.25}
 r\geq\rho(\gamma):=\frac4{3\gamma-2}
\end{align}
and every $\epsilon>0$,
\begin{align}\label{1.26}
 \left(\int_0^1\left|\sum_{1\leq t\leq X}a_t e(\alpha t^2)\right|^r
      \mathrm{d}\alpha\right)^{1/r}
 \ll_{\gamma,r,\epsilon}X^{1-2/r+\epsilon}.
\end{align}
\end{theorem}
\begin{xnotation}
For a measurable function $F$ on the circle $\mathbb{T}=\mathbb{R}/\mathbb{Z}$, we define
$$\|F\|_r=\left(\int_{\mathbb{T}}|F(\alpha)|^r\,\mathrm{d}\alpha\right)^{1/r},
\qquad 1\leq r<\infty,$$
$$\|x\|_{\mathbb T}=\min_{n\in\mathbb Z}|x-n|, \qquad \|F\|_\infty=\sup_{\alpha\in\mathbb{T}}|F(\alpha)|.
$$

\end{xnotation}
\section{Preliminaries and Auxiliary Estimates}
This section presents some preliminary estimates, including uniform approximation results for Piatetski--Shapiro prime sums, fourth-moment estimates, and classical derivative estimates. These results will be used in the subsequent sections.
For $X\geq2$, put
\begin{align}
&S(\alpha;X)=\sum_{p\leq X}(\log p)e(\alpha p^2),\qquad A_\gamma(\alpha;X)=\frac{1}{\gamma}\sum_{\substack{p\leq X\\p\in\mathcal{P}_\gamma}} p^{1-\gamma}(\log p)e(\alpha p^2),\label{2.1}\\
&B_\gamma(\alpha;X)=\sum_{\substack{p\leq X\\p\in\mathfrak{P}_\gamma}}e(\alpha p^2),
\qquad V_\gamma(\alpha;X)=\gamma\sum_{p\leq X}p^{\gamma-1}e(\alpha p^2), \label{2.2}\\
&D_\gamma=A_\gamma-S,\qquad E_\gamma=B_\gamma-V_\gamma.\label{2.3}
\end{align}
For $\gamma=1$, we have $D_1=E_1=0$. We use the following known approximation.
\begin{lemma}\label{T2.1}
For $\frac{75}{82}<\gamma<1$ and any fixed
$0<d_\gamma<\frac{82\gamma-75}{261}$, uniformly in $\alpha\in\mathds{T}$ and $Y\geq2$,
\begin{align}\label{2.4}
 \frac{1}{\gamma}\sum_{\substack{p\leq Y\\p\in\mathcal{P}_\gamma}}
 p^{2-\gamma}(\log p)e(\alpha p^2)
 -\sum_{p\leq Y}p(\log p)e(\alpha p^2)\ll Y^{2-d_\gamma}.
\end{align}
\end{lemma}
\begin{proof}
This follows from \cite[Lemma~2.2]{GLLZ},
which is based on \cite[Lemma~4.5]{RZZ},
by choosing
$$3d_\gamma<\delta^*<\frac{82\gamma-75}{87}$$
and noting that $d_\gamma<\gamma-1/2$. The endpoints of a period follow by continuity.
\end{proof}

\begin{lemma}\label{T2.2}
Under the hypotheses of Lemma \ref{T2.1},
\begin{align}\label{2.5}
\|{D_\gamma}\|_\infty\ll X^{1-d_\gamma},\qquad
\|{E_\gamma}\|_\infty\ll X^{\gamma-d_\gamma}.
\end{align}
\end{lemma}
\begin{proof}
Let
$$L_\gamma(\alpha;t)=\frac{1}{\gamma}\sum_{\substack{p\leq t\\p\in\mathcal{P}_\gamma}}
p^{2-\gamma}(\log p)e(\alpha p^2)
-\sum_{p\leq t}p(\log p)e(\alpha p^2).$$
Let $b_p=(\frac{p^{1-\gamma}}{\gamma}\mathbf{1}_{\mathcal P_\gamma}(p)-1)(\log p)e(\alpha p^2)$, we have $D_\gamma(\alpha;t)=\sum_{p\leq t} b_p$, by the definitions in \eqref{2.1}. Thus partial summation gives
$$D_\gamma(\alpha;X)=X^{-1}L_\gamma(\alpha;X)+\int_2^X t^{-2}L_\gamma(\alpha;t)\mathrm{d} t.$$
We can get $\|{D_\gamma}\|_\infty\ll X^{1-d_\gamma}$, by using \eqref{2.4}.

For $w_\gamma(t)=\gamma t^{\gamma-1}/\log t$, we have $E_\gamma(\alpha;X)=\sum_{p\leq X}b_p w_\gamma(p)$. Applying partial summation once more, we obtain
$$E_\gamma(\alpha;X)=w_\gamma(X)D_\gamma(\alpha;X)-\int_2^X w_\gamma'(t)D_\gamma(\alpha;t)\,\mathrm{d}t.$$
We have $\|{E_\gamma}\|_\infty\ll X^{\gamma-d_\gamma}$, by $\|{D_\gamma}\|_\infty\ll X^{1-d_\gamma}$, $w_\gamma(t)\ll t^{\gamma-1}$, $w_\gamma'(t)\ll t^{\gamma-2}$.
\end{proof}
For each positive integer $m$ we also use $r_2(m)\le4d(m)$, where $r_2(m):=\#\{(u,v)\in\mathds{Z}^2 : u^2+v^2=m\}$ and $d(m)$ is the divisor function (See \cite{HW}).

\begin{lemma}\label{T2.3}
Let $Y\geq2$, and let $c_t (1\leq t\leq Y)$ be an arbitrary sequence of complex numbers.
For every $\epsilon>0$, we have
\begin{align}\label{2.6}
 \int_\mathds{T}\left|\sum_{1\leq t\leq Y}c_t e(\alpha t^2)\right|^4\mathrm{d}\alpha
 \ll_\epsilon Y^\epsilon\left(\sum_{t\leq Y}|c_t|^2\right)^2.
\end{align}
\end{lemma}
\begin{proof}
Let $F(\alpha)=\sum_{t\leq Y}c_t e(\alpha t^2),$ we have
$$F(\alpha)^2=\sum_{2\leq m\leq 2Y^2}b_m e(\alpha m),$$
where
$$b_m=\sum_{\substack{1\leq t_1,t_2\leq Y\\t_1^2+t_2^2=m}}c_{t_1}c_{t_2}.$$
By the orthogonality relation, we have
\begin{align*}
\int_0^1|F(\alpha)|^4\mathrm{d}\alpha
=&\int_0^1(F(\alpha)^2)\overline{F(\alpha)^2}\mathrm{d}\alpha\\
=&\sum_{2\leq m\leq 2Y^2}|b_m|^2.
\end{align*}
By the Cauchy--Schwarz inequality, we obtain
\begin{align*}
|b_m|^2&=\left|\sum_{\substack{1\leq t_1,t_2\leq Y \\ t_1^2+t_2^2=m}}c_{t_1}c_{t_2}\right|^2\\&\leq r_2(m)\sum_{\substack{1\leq t_1,t_2\leq Y\\ t_1^2+t_2^2=m}}|c_{t_1}|^2|c_{t_2}|^2.
\end{align*}
By $r_2(m)\le4d(m)$, we have
\begin{align*}
\int_0^1|F_Y(\alpha)|^4\,\mathrm{d}\alpha
&\ll_\varepsilon
Y^\varepsilon
\sum_{2\leq m\leq2Y^2}
\sum_{\substack{1\leq t_1,t_2\leq Y\\
t_1^2+t_2^2=m}}
|c_{t_1}|^2|c_{t_2}|^2\\
&=
Y^\varepsilon
\sum_{1\leq t_1,t_2\leq Y}
|c_{t_1}|^2|c_{t_2}|^2\\
&=
Y^\varepsilon
\left(\sum_{1\leq t\leq Y}|c_t|^2\right)^2.
\end{align*}
\end{proof}
In the subsequent proof, we will also use  the classical van der Corput first- and second-derivative estimates for integrals \cite{St1993}, and the
third-derivative estimate for exponential sums \cite{GK}: let $\lambda$ is a positive parameter, if $|f'''|\asymp\lambda>0$ on an interval of length at most $L$, then
\begin{equation}\label{2.7}
 \left|\sum_m e(f(m))\right|
 \ll L\lambda^{1/6}+L^{1/2}\lambda^{-1/6},\qquad L\geq1.
\end{equation}
\section{A perturbed quadratic sum}
In this section, we establish a uniform estimate for a perturbed quadratic exponential sum. The proof combines Poisson summation, van der Corput's derivative estimates and the stationary phase method.
\begin{lemma}\label{T3.1}
Let $0<\gamma<1$, $w\in C_c^\infty((1/2,3))$, $M\geq2$ and
$1\leq |h|\leq M^{1-\gamma}$. Uniformly in $\alpha\in\mathbb R$,
\begin{align}\label{3.1}
\left|\sum_{t\geq 1}w(t/M)e(\alpha t^2+ht^\gamma)\right|
\ll_{\gamma,w} M^{2/3}+M^{1-\gamma/3}|h|^{-1/3}.
\end{align}
\end{lemma}
\begin{proof}
Complex conjugation replaces $(\alpha,h,w)$ by
$(-\alpha,-h,\overline w)$. Since the estimate is uniform in $\alpha$,
it suffices to consider $h>0$. Put
\begin{equation}\label{3.2}
 F=hM^\gamma,\qquad M^\gamma\leq F\leq M.
\end{equation}
By Dirichlet approximation with $Q=\lfloor M^{2/3}\rfloor$, write
\begin{equation}\label{3.3}
\alpha=a/q+\beta,\qquad (a,q)=1,\quad 1\leq q\leq Q,\quad
 |\beta|\leq(qQ)^{-1}.
\end{equation}
Let $B=\beta M^2$, $f(x)=Bx^2+Fx^\gamma$, and define
\begin{align}
 G(a,k;q)&=\sum_{u\pmod q}e((au^2+ku)/q),\notag\\
 \xi_k&=Mk/q,\qquad I_k=\int_{\mathbb R}w(x)e(f(x)-\xi_kx)\mathrm{d} x.
 \label{3.4}
\end{align}
The phase $f$ is evaluated only for positive $x$ in a fixed neighborhood of the support of $w$.

By decomposing the sum into residue classes modulo $q$ and applying the Poisson summation formula to each arithmetic progression, we obtain
\begin{equation}\label{3.5}
\sum_t w(t/M)e(\alpha t^2+ht^\gamma)
 =\frac {M}{q}\sum_{k\in\mathds{Z}}G(a,k;q)I_k.
\end{equation}
By modulus squared of a complex number, orthogonality of additive characters and distinguishing between the cases where $q$ is odd and even, we can obtain
\begin{equation}\label{3.6}
 |G(a,k;q)|\le(2q)^{1/2}.
\end{equation}
Write $L_0=F+|B|$. With a sufficiently large fixed $C$,
$K_0=\lceil CqL_0/M\rceil+2$ satisfies
\begin{equation}\label{3.8}
 \frac M{\sqrt q}\sum_{|k|>K_0}|I_k|
 \ll\frac{q^{3/2}}{M K_0}\ll1.
\end{equation}
For convenience, put
$$\phi_k(x)=f(x)-\xi_kx.$$
Applying integration by parts twice to $I_k$, we obtain
\begin{align*}
\frac{M}{\sqrt q}\sum_{|k|>K_0}|I_k|
&=\frac{M}{\sqrt q}\sum_{|k|>K_0}\frac{1}{(2\pi i)^2}\int_{\mathbb R}\left[\frac{1}{\phi_k'(x)}
\left(\frac{w(x)}{\phi_k'(x)}\right)'\right]'e(\phi_k(x))\,\mathrm{d}x\\
&\ll_{\gamma,w}\frac{M}{\sqrt q}\sum_{|k|>K_0}\left(\frac{M|k|}{q}\right)^{-2}\\
&\ll_{\gamma,w}\frac{M}{\sqrt q}\frac{q^2}{M^2K_0}\\
&=\frac{q^{3/2}}{MK_0}\\&\ll_{\gamma,w}1.
\end{align*}
Indeed, the integrand is a linear combination of terms involving
$$\frac{w''}{(\phi_k')^2},\qquad\frac{w'\phi_k''}{(\phi_k')^3},\qquad \frac{w\phi_k'''}{(\phi_k')^3},
\qquad\frac{w(\phi_k'')^2}{(\phi_k')^4},
$$
each of which is
$O_{\gamma,w}((M|k|/q)^{-2})$.

We now distinguish tworanges, for $|k|\leq K_0$.

Case 1: $qF\le K M^{4/3}$, where $K$ is a sufficiently large constant depending on $\gamma$. In particular, by $q|B|\ll M^{4/3}$ and $qF\le K M^{4/3}$
We have \begin{equation}\label{3.9}
\sqrt{q(F+|B|)}\ll_\gamma M^{2/3}.
\end{equation}
We show that
\begin{equation}\label{3.10}
\frac M{\sqrt q}\sum_{|k|\le K_0}|I_k|\ll_{\gamma,w}\frac{M}{\sqrt{q} F^{1/3}}+\sqrt{q(F+|B|)}+\sqrt{q}(\log(2M))^2.
\end{equation}
Let $J\subset[1/2,3]$ be an interval on which $f'$ is monotone, and put
$$\Omega_J=\sup_J f'-\inf_J f',\qquad \Delta=\frac{M}{q}.$$
We divide the integers $k$ with $|k|\leq K_0$ into twoclasses according to whether
$$\operatorname{dist}(\xi_k,f'(J))\leq\Delta$$ or not.
Since $\xi_k=Mk/q$, the spacing between consecutive values of $\xi_k$ is $\Delta$. Hence the number of
integers $k$ in the first class is$$O\left(1+\frac{q\Omega_J}{M}\right).$$
Moreover, if $|f''|\asymp\lambda>0$ on $J$, van der Corput's second-derivative estimate gives
$$\left|\int_J w(x)e(f(x)-\xi_kx)\,\mathrm{d}x\right|\ll_{\gamma,w}\lambda^{-1/2}.$$
We have
$$\sum_{\operatorname{dist}(\xi_k,f'(J))\leq\Delta}|I_{k,J}|\ll_{\gamma,w}\left(1+\frac{q\Omega_J}{M}\right)\lambda^{-1/2}.$$
For the remaining integers $k$, the derivative $f'(x)-\xi_k$ is monotone on $J$ and satisfies
$$|f'(x)-\xi_k|\geq\operatorname{dist}(\xi_k,f'(J))>\Delta.$$
By van der Corput's first-derivative estimate,  when $\operatorname{dist}(\xi_k,f'(J))\geq\Delta$, we can obtain
$$|I_{k,J}|=\left|\int_J w(x)e(f(x)-\xi_kx)\,\mathrm{d}x\right|\ll_w\frac{1}{\operatorname{dist}(\xi_k,f'(J))}.$$
Summing over the lattice points on either side of $f'(J)$ and recalling that $K_0\ll M^{O(1)}$, we find
that the contribution from the second class is
$$\sum_{\operatorname{dist}(\xi_k,f'(J))\geq\Delta}|I_{k,J}|\ll_w\frac{q}{M}\sum_{1\leq j\leq 2K_0+1}\frac{1}{j}\ll_w\frac{q}{M}\log(2M).$$
Combining the assumption $|f''|\asymp\lambda>0$ on $J$ and the contributions from the two classes yields
\begin{align}\label{3.11}
\sum_{|k|\leq K_0}\left|\int_J w(x)e(f(x)-\xi_kx)\,\mathrm{d}x\right|
\ll_{\gamma,w}\left(1+\frac{q\Omega_J}{M}\right)\lambda^{-1/2}+\frac{q}{M}\log(2M).
\end{align}
We can also get the trivial-bound version of \eqref{3.11} with $|J|$ in place of $\lambda^{-1/2}$, by applying the trivial bound to $|I_{k,J}|$ of $\sum_{\operatorname{dist}(\xi_k,f'(J))\leq\Delta}|I_{k,J}|$.\\
If $|B|\geq C_\gamma F$ for a sufficiently large $C_\gamma$, then $|f''|\asymp |B|$ and $\Omega_J\ll|B|$ on $J=[1/2,3]$. \eqref{3.11} bounds its contribution to the left-hand side of \eqref{3.10} by
$$\ll M(\sqrt{q|B|})^{-1}+\sqrt{q|B|}+\sqrt q\log(2M),$$
which is acceptable.\\
Otherwise $|B|\le C_\gamma F$, then
\begin{align}\label{3.12}
|f''(x)|\ll_\gamma F,\qquad f'''(x)=\gamma(\gamma-1)(\gamma-2)Fx^{\gamma-3} \asymp_\gamma F
\end{align}
for $x\in[1/2,3]$.
We partition $[1/2,3]$ into the region $|f''(x)|\leq F^{2/3}$ and the dyadic regions
$$\lambda<|f''(x)|\leq 2\lambda,\qquad\lambda=2^jF^{2/3},\quad j\geq0.$$
Since $f'''(x)>0$, the function $f''$ is strictly increasing. Splitting further at a zero of $f''$, if necessary, we obtain at most two subintervals for each region, on each of which $f'$ is monotone.
For each subinterval $J$ of the first region,
the mean value theorem and \eqref{3.11} give
$$
|J|\ll_\gamma\frac{F^{2/3}}{F}=F^{-1/3}.
$$
Consequently,
$$
\Omega_J
\leq |J|\sup_{x\in J}|f''(x)|
\ll_\gamma F^{1/3}.
$$
Applying the trivial-bound version of \eqref{3.11}, we obtain
\begin{align*}
&\frac{M}{\sqrt q}\sum_{|k|\leq K_0}\left|\int_J w(x)e(f(x)-\xi_kx)\,\mathrm{d}x\right|\\
&\ll_{\gamma,w}\frac{M}{\sqrt q}\left[\left(1+\frac{qF^{1/3}}{M}\right)F^{-1/3}+\frac qM\log(2M)\right]\\
&\ll_{\gamma,w}\frac{M}{\sqrt q F^{1/3}}+\sqrt q\log(2M).
\end{align*}
For each subinterval $J$ of a dyadic region
$\lambda<|f''(x)|\leq2\lambda$, the same argument yields
$$|J|\ll_\gamma\frac{\lambda}{F},\qquad\Omega_J\ll_\gamma\frac{\lambda^2}{F}.$$
Substituting these bounds into \eqref{3.11},
we deduce that
\begin{align*}
&\frac{M}{\sqrt q}\sum_{|k|\leq K_0}\left|\int_J w(x)e(f(x)-\xi_kx)\,\mathrm{d}x\right|\\
&\ll_{\gamma,w}\frac{M}{\sqrt q\lambda^{1/2}}+\frac{\sqrt q\lambda^{3/2}}{F}+\sqrt q\log(2M).
\end{align*}
By \eqref{3.12}, every nonempty dyadic region
satisfies $F^{2/3}\leq\lambda\ll_\gamma F$.
Summing over $\lambda=2^jF^{2/3}$ in this range,
we have
$$\sum_\lambda\lambda^{-1/2}\ll F^{-1/3},\qquad\sum_\lambda\lambda^{3/2}\ll_\gamma F^{3/2},$$
and the number of such dyadic regions is
$O_\gamma(\log(2F))$.
Combining the contributions from all subintervals
and recalling that $F\leq M$, we conclude that
$$\frac{M}{\sqrt q}\sum_{|k|\leq K_0}|I_k|\ll_{\gamma,w}\frac{M}{\sqrt q F^{1/3}}+\sqrt{qF}+\sqrt q(\log(2M))^2.$$
This completes the proof of \eqref{3.10} and also establishes Case 1 of \eqref{3.1} by \eqref{3.5}, \eqref{3.6}, \eqref{3.8}, \eqref{3.9}.

Case 2: $qF>KM^{4/3}$.
By $q|B|\ll M^{4/3}$, we have
$$\frac{|B|}{F}\ll\frac{1}{K}.$$
Taking $K=K(\gamma)$ sufficiently large, we obtain
\begin{align}\label{3.13}
-f''(x)\asymp_\gamma F,\qquad f'''(x)\asymp_\gamma F,\qquad |f^{(j)}(x)|\ll_{\gamma,j}F\quad(j\geq1)
\end{align}
uniformly for $x\in[1/8,5]$.
Since $f''(x)<0$, the function $f'$ is strictly decreasing.\\
Thus, if $\xi_k\notin f'([1/4,4])$, the phase
derivative satisfies
$|f'(x)-\xi_k|\gg_\gamma F$
on the support of $w$.
By the first-derivative estimate and applying integration by parts, we obtain
$I_k\ll_{\gamma,w}F^{-1}$.\\
If $\xi_k\in f'([1/4,4])$, there exists a unique
$x_k\in[1/4,4]$ satisfying
$$f'(x_k)=\xi_k=\frac{Mk}{q}.$$
To apply the stationary phase theorem uniformly in $k$, put
$$\phi_k(x)=F^{-1}(f(x)-\xi_kx).$$
It follows from \eqref{3.13} that the derivatives
of $\phi_k$ are uniformly bounded and that
$-\phi_k''(x)\asymp_\gamma1$ on $[1/8,5]$.
Moreover, its unique stationary point $x_k$ lies in
the fixed compact interval $[1/4,4]$.
Hence, by the one-dimensional stationary phase theorem
\cite[Theorem 7.7.5]{H1990}, we have
\begin{equation}\label{3.14}
I_k=\frac{w(x_k)}{|f''(x_k)|^{1/2}}e\left(f(x_k)-\xi_kx_k-\frac18\right)+O_{\gamma,w}(F^{-1}).
\end{equation}
This estimate remains uniform when $x_k$ lies outside
the support of $w$, in which case the main term vanishes.\\
Furthermore, since $L_0\asymp F$ and
$qF/M\gg_\gamma M^{1/3}$, we have
$$K_0\ll_\gamma\frac{qF}{M}.$$
Combining \eqref{3.5}, \eqref{3.6} and \eqref{3.8},
we find that the total contribution of the error terms of \eqref{3.14} and the terms of $|k|>K_0$ is
\begin{equation}\label{3.15}
\ll_{\gamma,w}
\frac{M}{\sqrt q}\cdot\frac{qF}{M}\cdot F^{-1}+1
\ll_{\gamma,w}\sqrt q+1.
\end{equation}
We now turn to the main term in \eqref{3.5}.
For $\xi_k\in f'([1/4,4])$, define the dual phase
$$\Phi(k)=f(x_k)-\frac{Mk}{q}x_k.$$
Differentiating the relation $f'(x_k)=Mk/q$ gives
$$\frac{\mathrm{d}x_k}{\mathrm{d}k}=\frac{M}{qf''(x_k)}.$$
Consequently,
\begin{align}\label{3.16}
\Phi'(k)&=-\frac{M}{q}x_k,\qquad \Phi''(k)=-\frac{(M/q)^2}{f''(x_k)}, \notag\\ |\Phi'''(k)|&\asymp_\gamma\Lambda:=\frac{M^3}{q^3F^2}.\qquad\Phi'''(k)=\frac{(M/q)^3f'''(x_k)}{f''(x_k)^3}.
\end{align}
We write
$k=2\ell+u$, where $u\in\{0,1\}$.
Let $\bar a$ denote a multiplicative inverse of $a$
modulo $q$. Making the change of variable
$v\mapsto v-\bar a\ell$, yields
\begin{equation}\label{3.17}
G(a,2\ell+u;q)=G(a,u;q)e\left(-\frac{\bar a(\ell^2+u\ell)}{q}\right).
\end{equation}
This identity holds for both odd and even $q$.
For each fixed $u$, put
$$\Psi_u(\ell)=\Phi(2\ell+u)-\frac{\bar a(\ell^2+u\ell)}{q}.$$
Since the second term is a quadratic polynomial in $\ell$,
we have
$$|\Psi_u'''(\ell)|=8|\Phi'''(2\ell+u)|\asymp_\gamma\Lambda.$$
The corresponding summation interval has length
$O_\gamma(qF/M)$. Applying the third-derivative estimate
\eqref{2.7}, we obtain, uniformly for every
subinterval $J$ of this interval,
\begin{equation}\label{3.18}
\left|\sum_{\ell\in J}e(\Psi_u(\ell))\right|\ll_\gamma\frac{qF}{M}\Lambda^{1/6}
+\left(\frac{qF}{M}\right)^{1/2}\Lambda^{-1/6}.
\end{equation}
By \eqref{3.13}, we have
$$\sup_k|\frac{w(x_k)}{\sqrt{-f''(x_k)}}|\ll_{\gamma,w}F^{-1/2}.$$
Moreover, since $x_k$ is monotone in $k$, we obtain
\begin{align}
\int_{1/4}^{4}
\left|\frac{\mathrm{d}}{\mathrm{d}x}
\left(\frac{w(x)}{\sqrt{-f''(x)}}\right)
\right|\,\mathrm{d}x
\ll_\gamma  F^{-1/2}\int_{1/4}^{4}(|w'|+|{w}|)\mathrm{d}x.
\end{align}
Thus both the supremum and the total variation of the
weight are $O_{\gamma,w}(F^{-1/2})$.

Finally, applying partial summation and combining
\eqref{3.6}, \eqref{3.14},
\eqref{3.15} and \eqref{3.18}, we conclude that
\[
\begin{aligned}
&\left|\sum_t w(t/M)e(\alpha t^2+ht^\gamma)\right|\\
&\ll_{\gamma,w}
\frac{M}{\sqrt{qF}}
\left\{
\frac{qF}{M}\Lambda^{1/6}
+\left(\frac{qF}{M}\right)^{1/2}\Lambda^{-1/6}
\right\}
+\sqrt q+1\\
&\ll_{\gamma,w}
M^{1/2}F^{1/6}+q^{1/2}F^{1/3}+\sqrt q+1\\
&\ll_{\gamma,w}M^{2/3},
\end{aligned}
\]
where the last inequality follows from $F\leq M$
and $q\leq M^{2/3}$.
This establishes \eqref{3.1} in Case 2 and completes the proof.

\end{proof}

\section{Proof of the restriction estimate}
Let $2/3<\gamma<1$, $M\ge2$, $b=\gamma-2/3>0$, and
$I\subset(M,2M]$ be any interval of integers. Fix a real smooth weight
$w$ supported in $(1/2,3)$ with $0\le w\le1$ and $w=1$ on $[1,2]$.

\begin{lemma}\label{T4.1}
There exists a nonnegative weight $\nu(t)$ supported on
$M/2<t<3M$ and a fixed constant $C>0$ such that
\begin{align}
 \nu(t)&\geq M^{1-\gamma}\mathbf1_{\mathcal{N}_\gamma}(t)\qquad(t\in I),
        \label{4.1}\\
 K_\nu(\alpha)&:=\sum_t\nu(t)e(\alpha t^2)
   =C\sum_t w(t/M)e(\alpha t^2)+O_{\gamma,w}(M^{1-b}).
        \label{4.2}
\end{align}
In particular, $\sum_t\nu(t)\ll M$.
\end{lemma}
\begin{proof}
Set $H=\max(1,\lfloor M^{1-\gamma}/4\rfloor)$, and let
\begin{align*}\mathcal F_H(x)&=H^{-1}\left|\sum_{j=0}^{H-1}e(jx)\right|^2=
H^{-1}(\sum_{j=0}^{H-1}e(jx))(\sum_{r=0}^{H-1}e(-rx))\\
&=H^{-1}\sum_{j=0}^{H-1}\sum_{j=0}^{H-1}e((j-r)x)=H^{-1}\sum_{|h|<H}(H-|h|)e(hx)\\
&=\sum_{|h|<H}(1-|h|/H)e(hx).
\end{align*}
For $t\in\mathcal{N}_\gamma\cap I$, an integer $n$ belongs to$[t^\gamma,(t+1)^\gamma)$, so
$\|t^\gamma\|_{\mathds{T}}\leq|t^\gamma-n|\leq(t+1)^\gamma-t^\gamma=\gamma\theta^{\gamma-1}\leq M^{\gamma-1}$, where $\theta\in(t,t+1)$. If $H\ge2$, then $H\|t^\gamma\|_{\mathds{T}}\leq1/4$ and $\mathcal F_H(t^\gamma)\geq4H/\pi^2\gg M^{1-\gamma}$. Thus $\nu(t)=Cw(t/M)\mathcal F_H(t^\gamma)$ satisfies \eqref{4.1} for sufficiently large fixed $C$. By separating the term corresponding to $h=0$, we obtain
\begin{align*}
K_\nu(\alpha)&=C\sum_{|h|<H}(1-|h|/H)\sum_tw(t/M)e(\alpha t^2+ht^\gamma)\\
&=C\sum_tw(t/M)e(\alpha t^2)+C\sum_{0<|h|<H}(1-|h|/H)\sum_tw(t/M)e(\alpha t^2+ht^\gamma).
\end{align*}
By Lemma \ref{T3.1},
\begin{align*}
\left|K_\nu(\alpha)-C\sum_t w(t/M)e(\alpha t^2)\right|
&\leq C\sum_{0<|h|<H}(1-|h|/H)\left|\sum_tw(t/M)e(\alpha t^2+ht^\gamma)\right|\\
&\ll\sum_{1\le h<H}\bigl(M^{2/3}+M^{1-\gamma/3}h^{-1/3}\bigr)\\
&\ll M^{2/3}H+M^{1-\gamma/3}H^{2/3}\ll M^{5/3-\gamma}=M^{1-b}.
\end{align*}
If $H=1$, then $\mathcal F_1=1$ and $M^{1-\gamma}<8$. If $C\geq8$, We have $\nu(t)=C\geq M^{1-\gamma}$. Thus \eqref{4.1} holds in this case. Finally, setting $\alpha=0$ in \eqref{4.2}
and using the support condition of $w$ together with
$b>0$, we obtain
$$\sum_t\nu(t)=C\sum_t w(t/M)+O_{\gamma,w}(M^{1-b})\ll_{\gamma,w} M.$$
\end{proof}

We now present the proof of Theorem \ref{T1.6}
\begin{proof}[Proof of Theorem \ref{T1.6}]
By dyadic decomposition it suffices to treat
$P(\alpha)=\sum_{t\in I}a_t e(\alpha t^2)$ with
$|a_t|\leq M^{1-\gamma}\mathbf{1}_{\mathcal{N}_\gamma}(t)$; the constant
$2^{1-\gamma}$ in the original coefficients is harmless.
Counting the integers $m$ in $[M^\gamma,(2M+1)^\gamma]$ gives
$\#(\mathcal{N}_\gamma\cap I)\leq[(M^\gamma,(2M+1)^\gamma)\cap\mathds{Z}]\ll M^\gamma$, we have
\begin{align}\label{4.3}
{P}_\infty\ll M,\qquad \sum_t|a_t|^2\ll M^{2-\gamma},\qquad
\|{P}\|_4^4\ll_\varepsilon M^{4-2\gamma+\varepsilon}.
\end{align}
In establishing the final inequality, we apply \eqref{2.6}.
For $u>0$ set $\mathcal L_u=\{\alpha:|P(\alpha)|>uM\}$ and
$\mu_u=|\mathcal L_u|$. Let
$g=\mathbf1_{\mathcal L_u}\overline P/|P|$ (zero off $\mathcal L_u$),
$z_t=\int_\mathds{T} g(\alpha)e(\alpha t^2)\mathrm{d}\alpha$ and extend $a_t$ by
zero outside $I$. By Lemma \ref{T4.1} and Cauchy--Schwarz, we can get
\begin{align}
(uM\mu_u)^2\leq\left|\int_{\mathcal{L}_u}|P(\alpha)|\right|^2&=\left|\sum_t a_t z_t\right|^2
\leq\left(\sum_t\nu(t)\right)\left(\sum_t\nu(t)|z_t|^2\right)
\ll M\sum_t\nu(t)|z_t|^2,\label{4.4}\\
\sum_t\nu(t)|z_t|^2
&=\iint_{\mathds{T}^2}g(\alpha)\overline{g(\beta)}K_\nu(\alpha-\beta)\mathrm{d}\alpha\mathrm{d}\beta\notag\\
&\leq C\sum_{t\leq3M}|z_t|^2+O(M^{1-b}\mu_u^2).\label{4.5}
\end{align}
By \eqref{2.6} and  H\"older's inequality, we have
\begin{align*}
A^2=\sum_{t\le3M}|z_t|^2=\int_\mathds{T}g(\alpha)(\sum_{t\le3M}\overline{z_t}
e(\alpha t^2))\mathrm{d}\alpha\leq \parallel g(\alpha)\parallel_{\frac{4}{3}}\parallel \sum_{t\le3M}\overline{z_t}e(\alpha t^2)\parallel_4\ll M^\varepsilon\mu_u^{3/4}A.
\end{align*}
Thus
$$u^2 M^2\mu_u^2\ll M^{1+\varepsilon}\mu_u^{3/2}+M^{2-b}\mu_u^2.$$
For $u\ge u_0=C_0 M^{-b/2}$ with $C_0$ sufficiently large, it can be
absorbed, giving
\begin{equation}\label{4.6}
 \mu_u\ll_\varepsilon M^{-2+\varepsilon}u^{-4}\qquad(u\ge u_0).
\end{equation}
Let $r\geq\rho(\gamma)>4$. By \eqref{4.3},
there exists a sufficiently large fixed constant $U>u_0$
such that $\|P\|_\infty\leq UM$. Consequently,
$\mu_u=0$ for $u\geq U$.\\
For $\alpha\in\mathcal{L}_{u_0}$, we have
$$|P(\alpha)|^r=\left(M\frac{|P(\alpha)|}{M}\right)^r=M^r\left(u_0^r+r\int_{u_0}^{|P(\alpha)|/M}u^{r-1}\,\mathrm{d}u\right).$$
Integrating over $\mathcal{L}_{u_0}$ and interchanging the order of integration, we obtain
\begin{align*}
\int_{|P|>u_0M}|P(\alpha)|^r\,\mathrm{d}\alpha=M^r\left(u_0^r\mu_{u_0}+r\int_{u_0}^{\infty}
u^{r-1}\mu_u\,\mathrm{d}u\right).
\end{align*}
In view of \eqref{4.6} and the fact that $\mu_u=0$ for $u\geq U$, it follows that
\begin{align}\label{4.7}
\int_{|P|>u_0M}|P(\alpha)|^r\,\mathrm{d}\alpha \ll_{\varepsilon,r}M^{r-2+\varepsilon}\left(u_0^{r-4}+ \int_{u_0}^{U}u^{r-5}\,\mathrm{d}u\right)\ll_{\varepsilon,r}M^{r-2+\varepsilon},
\end{align}
where the last inequality follows from $r>4$
and the fact that $U$ is fixed.\\
When $|P|\leq u_0 M$,
\begin{align}\label{4.8}
\int_{|P|\le u_0M}|P|^r\mathrm{d}\alpha\leq (u_0M)^{r-4}\|P\|_4^4\ll M^{r-2+2(1-\gamma)-\frac b2(r-4)+\varepsilon}.
\end{align}
The exponent of \eqref{4.8} is at most $r-2+\varepsilon$ exactly when $r\geq\frac{4}{3\gamma-2}$.
Combining \eqref{4.7} and \eqref{4.8} and summing the resulting norms over dyadic blocks proves \eqref{1.26}, since
$1-2/r>0$.
\end{proof}

\section{Quantitative Fourier comparison}

In the preceding discussion, Theorem \ref{T1.6} was established under condition $2/3<\gamma<1$. Now put $\gamma=1$, we have $\rho(1)=4$. The ordinary quadratic prime sum satisfies${S}_r\ll X^{1-2/r+\varepsilon}$ for $r\ge4$, by \eqref{2.6} and interpolation with $\parallel S\parallel_\infty\ll X\log X$.

\begin{lemma}\label{T5.1}
For $75/82<\gamma\leq1$ and $r\geq\rho(\gamma)$,
\begin{align}
\|A_\gamma\|_r,\ \|D_\gamma\|_r,\ \|S_r\|
       &\ll X^{1-2/r+\epsilon},\label{5.1}\\
\|B_\gamma\|_r,\ \|V_\gamma\|_r,\ \|E_\gamma\|_r
       &\ll X^{\gamma-2/r+\epsilon}.\label{5.2}
\end{align}
For $75/82<\gamma<1$, every admissible $d_\gamma$ from
Lemma~\ref{2.1}, and $r>v\geq\rho(\gamma)$,
\begin{align}
\|D_\gamma\|_r
 &\ll X^{1-2/r-d_\gamma(1-v/r)+\varepsilon},
       \label{5.3}\\
\|E_\gamma\|_r
 &\ll X^{\gamma-2/r-d_\gamma(1-v/r)+\varepsilon}.
       \label{5.4}
\end{align}
\end{lemma}
\begin{proof}
For $\gamma<1$, we apply Theorem \ref{T1.6} to
$\gamma A_\gamma/\log X$ and absorb the logarithmic
factor into $X^\varepsilon$, thereby obtaining the
desired estimate for $A_\gamma$.
For $\gamma=1$, the estimate follows directly from
$A_1=S$. Since $D_\gamma=A_\gamma-S$, Minkowski's
inequality yields
\[
\|D_\gamma\|_r
\leq \|A_\gamma\|_r+\|S\|_r
\ll X^{1-2/r+\varepsilon}.
\]
Applying Abel summation and Minkowski's inequality, together with \eqref{5.1}, we obtain
$$\|{B_\gamma}\|_r,\ \|{V_\gamma}\|_r\ll X^{\gamma-2/r+\varepsilon}+\int_2^X t^{\gamma-1-2/r+\varepsilon}\mathrm{d} t\ll X^{\gamma-2/r+\varepsilon}.$$
$\|{E_\gamma}\|_r$ can be treated in the same way as $\|{D_\gamma}\|_r$.\\
For $r>v\geq\rho(\gamma)$, we have
\begin{align*}
\|D_\gamma\|_r^r
=\int_{\mathbb T}|D_\gamma(\alpha)|^{r-v}|D_\gamma(\alpha)|^v\,\mathrm{d}\alpha
\leq\|D_\gamma\|_\infty^{r-v}\|D_\gamma\|_v^v.
\end{align*}
Applying Lemma \eqref{2.2} together with \eqref{5.1}, with $r$ replaced by $v$,
we obtain
\begin{align*}
\|D_\gamma\|_r&\leq\|D_\gamma\|_\infty^{1-v/r}\|D_\gamma\|_v^{v/r}\\
&\ll X^{(1-d_\gamma)(1-v/r)}X^{(1-2/v+\varepsilon)v/r}\\
&=X^{1-2/r-d_\gamma(1-v/r)+\varepsilon v/r}\\
&\leq X^{1-2/r-d_\gamma(1-v/r)+\varepsilon}.
\end{align*}
This establishes \eqref{5.3}, and \eqref{5.4} can be treated in the same way as \eqref{5.3}.
\end{proof}

\begin{lemma}\label{T5.2}
Assume \eqref{1.12} and $\mathcal{I}\ne\varnothing$.
For every fixed $0<\kappa<2\eta_*$,
\begin{align}
\int_\mathbb{T}\left|\prod_{i=1}^s A_{\gamma_i}-S^s\right|\mathrm{d}\alpha
      &\ll X^{s-2-\kappa},\label{5.5}\\
\int_\mathbb{T}\left|\prod_{i=1}^s B_{\gamma_i}-\prod_{i=1}^s V_{\gamma_i}\right|\mathrm{d}\alpha
      &\ll X^{G-2-\kappa}.\label{5.6}
\end{align}
If $\mathcal{I}=\varnothing$, both integrands vanish.
\end{lemma}
\begin{proof}
For brevity, we suppress the dependence on $\alpha$ and $X$,
and write $A_i=A_{\gamma_i}$, $B_i=B_{\gamma_i}$, $V_i=V_{\gamma_i}$, $D_i=D_{\gamma_i}$ and $E_i=E_{\gamma_i}$. By the identity
\begin{align}\label{5.7}
\prod_{i=1}^s F_i-\prod_{i=1}^s G_i=\sum_{j=1}^s(F_j-G_j)\prod_{i<j}G_i\prod_{i>j}F_i,
\end{align}
we obtain
\begin{align*}
\prod_{i=1}^s A_i-S^s&=\sum_{j\in\mathcal{I}}
D_j S^{j-1}\prod_{i>j}A_i,\\
\prod_{i=1}^s B_i-\prod_{i=1}^s V_i&=\sum_{j\in\mathcal{I}}E_j\prod_{i<j}V_i\prod_{i>j}B_i.
\end{align*}
When $j\notin\mathcal{I}$, we have $\gamma_j=1$ and $D_j=E_j=0$.\\
For each $j\in\mathcal{I}$, put
$$m_j=\min\left\{1,\frac{H-1}{c_j}\right\}.$$
By the definition of $\eta_*$, we have
$$\kappa<2\eta_*=\min_{j\in\mathcal{I}}d_j^*m_j.$$
Thus, we may choose $0<d_j<d_j^*$ sufficiently close
to $d_j^*$ such that
\begin{align}\label{5.8}
\kappa<\sigma:=\min_{j\in\mathcal{I}}d_jm_j.
\end{align}
Fix $j\in\mathcal{I}$ and write
$$h_j=\sum_{i\ne j}c_i=H-c_j.$$

We distinguish two cases according to the size of $h_j$.\\
Case 1: $h_j<1$.
Choose
\begin{align}\label{5.9}
r_i=c_i^{-1}\quad(i\ne j),\qquad r_j=(1-h_j)^{-1},\qquad v_j=c_j^{-1}.
\end{align}
It follows that
$$\sum_{i=1}^s\frac{1}{r_i}=h_j+(1-h_j)=1.$$
Moreover, since $H>1$, we have
$$1-h_j=1-H+c_j<c_j,$$
which implies $r_j>v_j=\rho(\gamma_j)$.
Consequently,
$$1-\frac{v_j}{r_j}=1-\frac{1-h_j}{c_j}=\frac{H-1}{c_j}=m_j.$$
Applying H\"older's inequality together with
\eqref{5.1} and \eqref{5.3}, we obtain
\begin{align*}
&\int_{\mathbb T}|D_j||S|^{j-1}
\prod_{i>j}|A_i|\,\mathrm{d}\alpha\\
&\leq \|D_j\|_{r_j}
\prod_{i<j}\|S\|_{r_i}
\prod_{i>j}\|A_i\|_{r_i}\\
&\ll X^{1-2/r_j-d_jm_j+\varepsilon}
\prod_{i\ne j}X^{1-2/r_i+\varepsilon}\\
&=X^{s-2-d_jm_j+s\varepsilon}.
\end{align*}
Similarly, by \eqref{5.2} and \eqref{5.4}, we have
$$\int_{\mathds{T}}|E_j|\prod_{i<j}|V_i|\prod_{i>j}|B_i|\,\mathrm{d}\alpha\ll X^{G-2-d_jm_j+s\epsilon}.$$
Case 2: $h_j\geq1$.
In this case, we estimate the difference factor in
$L^\infty$ and choose
$r_i={h_j}/{c_i}$ $(i\neq j).$
Since $h_j\geq1$, we have
$r_i\geq c_i^{-1}=\rho(\gamma_i)$ and
\[
\sum_{i\ne j}\frac{1}{r_i}
=\frac{1}{h_j}\sum_{i\ne j}c_i=1.
\]
Furthermore, $H-1\geq c_j$, so that $m_j=1$.
By H\"older's inequality, Lemma \ref{T2.2} and \eqref{5.1},
we obtain
\begin{align*}
&\int_{\mathds{T}}|D_j||S|^{j-1}
\prod_{i>j}|A_i|\,\mathrm{d}\alpha\\
&\leq \|D_j\|_\infty
\prod_{i<j}\|S\|_{r_i}
\prod_{i>j}\|A_i\|_{r_i}\\
&\ll X^{1-d_j}
\prod_{i\ne j}X^{1-2/r_i+\epsilon}\\
&\ll X^{s-2-d_jm_j+(s-1)\epsilon}\ll X^{s-2-d_jm_j+s\epsilon}.
\end{align*}
The same argument, using the corresponding estimates
for $E_j$, $V_i$ and $B_i$, we have
$$\int_{\mathds{T}}|E_j|\prod_{i<j}|V_i|\prod_{i>j}|B_i|\,\mathrm{d}\alpha\ll X^{G-2-d_jm_j+s\epsilon}.$$
Combining the two cases and recalling that
$d_jm_j\geq\sigma$ for every $j\in\mathcal I$, we obtain
\begin{align*}
\int_{\mathds{T}}
\left|\prod_{i=1}^s A_i-S^s\right|
\,\mathrm{d}\alpha
\ll X^{s-2-\sigma+s\epsilon},
\int_{\mathds{T}}
\left|\prod_{i=1}^s B_i-\prod_{i=1}^s V_i\right|
\,\mathrm{d}\alpha
\ll X^{G-2-\sigma+s\epsilon}.
\end{align*}
Finally, choosing $\epsilon>0$ sufficiently small
such that $s\epsilon<\sigma-\kappa$, we obtain
\eqref{5.5} and \eqref{5.6}.
If $\mathcal I=\varnothing$, then $A_i=S$ and
$B_i=V_i$ for all $i$, so both integrands vanish
identically.
This completes the proof.
\end{proof}

Proof of \eqref{1.13} and \eqref{1.14}.
We take $X=\sqrt{n}$, by the orthogonality of exponential functions, we have
\begin{align}
R_{\gamma}(n)&=\int_\mathds{T}\prod_{i=1}^s A_i(\alpha;X)e(-n\alpha)\mathrm{d}\alpha,
&R_0(n)&=\int_\mathds{T} S(\alpha;X)^s e(-n\alpha)\mathrm{d}\alpha,\label{5.10}\\
r_{\gamma}(n)&=\int_\mathds{T}\prod_{i=1}^s B_i(\alpha;X)e(-n\alpha)\mathrm{d}\alpha,
&U_{\gamma}(n)&=\int_\mathds{T}\prod_{i=1}^s V_i(\alpha;X)
e(-n\alpha)\mathrm{d}\alpha.\label{5.11}
\end{align}
Suppose that $\mathcal{I}\ne\varnothing$. For any fixed $0<\eta<\eta_*$, we choose
$\kappa=2\eta$, so that the hypothesis of Lemma \ref{T5.2} is satisfied. Since $|e(-n\alpha)|=1$, it follows from \eqref{5.5} and \eqref{5.10} that
$$|R_{\boldsymbol{\gamma}}(n)-R_0(n)| \leq\int_{\mathbb{T}}\left|\prod_{i=1}^sA_i-S^s\right|
\,\mathrm{d}\alpha\ll n^{s/2-1-\eta}$$
Similarly, combining \eqref{5.6} and \eqref{5.11},
we obtain
$$|r_{\boldsymbol{\gamma}}(n)-U_{\boldsymbol{\gamma}}(n)|\leq\int_{\mathbb{T}}
\left|\prod_{i=1}^s B_i-\prod_{i=1}^s V_i\right|
\,\mathrm{d}\alpha\ll n^{G/2-1-\eta}$$
If $\mathcal{I}=\varnothing$, then $A_i=S$ and
$B_i=V_i$ for all $i$, and hence the corresponding
comparisons are exact identities.
This completes the proof of \eqref{1.13}
and \eqref{1.14}.

\section{Asymptotic Formulae for Ordinary-Prime Models}
For $s\geq5$, the standard estimates for the singular series (see Hua \cite{Hua1938,Hua1965}) give
\begin{equation}\label{6.1}
\mathfrak{S}(n)\ll_s 1,\qquad \mathfrak{S}(n)\gg_s 1 \quad(n\equiv s\pmod{24}).
\end{equation}
The congruence condition arises from the fact that $p^2\equiv1\pmod{24}$ for every prime $p>3$. We note that the primes $2$ and $3$ are not excluded from the counting functions.
To evaluate $U_{\boldsymbol{\gamma}}(n)$, we establish a weighted version of the classical circle-method asymptotic formula for sums of prime squares, allowing the power weights to vary with the individual variables.
\begin{lemma}\label{T6.1}
Let $s\ge5$ and $1/2<\gamma_i\leq1$ for all $i$. Then, for every fixed $A>0$,
\begin{align}
T_{\gamma}(n)&:=\sum_{p_1^2+\cdots+p_s^2=n}\prod_{i=1}^s\gamma_i p_i^{\gamma_i-1}\log p_i\notag\\
&=J(\gamma)\mathfrak{S}(n)n^{G/2-1}+O_A\left(n^{G/2-1}(\log n)^{-A}\right),\label{6.2}\\
U_{\gamma}(n)&=2^s J(\gamma)\mathfrak{S}(n)\frac{n^{G/2-1}}{(\log n)^s}+O\left(\frac{n^{G/2-1}}{(\log n)^{s+1}}\right).\label{6.3}
\end{align}
\end{lemma}
\begin{proof}
Put $X=\sqrt n$ and $L=\log X$. Define
$$T_{\gamma}(\alpha;Y)=\gamma\sum_{p\le Y}p^{\gamma-1}\log p\,e(\alpha p^2)\qquad
and\qquad
t_{\gamma}(\beta)=\gamma\int_0^X t^{\gamma-1}e(\beta t^2)\,\mathrm{d}t.$$
By orthogonality, we have
$$T_{\boldsymbol{\gamma}}(n)=\int_{\mathbb T}\prod_{i=1}^s T_{\gamma_i}(\alpha;X)e(-n\alpha)\,\mathrm{d}\alpha.$$
We first establish a fourth-moment estimate for quadratic
exponential sums. Let
$d_4(m):=\#\left\{(a_1,a_2,a_3,a_4)\in\mathbb N^4:a_1a_2a_3a_4=m\right\}$
and
$r_2(m):=\#\left\{(a,b)\in\mathbb Z^2:a^2+b^2=m\right\}$.
Using
$r_2(m)\leq4d(m)$ and $d(m)^2\leq d_4(m)$,
together with
$$
\sum_{m\le Z}d_4(m)=\sum_{abcd\leq Z}\mathbf{1}=\sum_{abc\leq Z}\lfloor{\frac{Z}{abc}}\rfloor\leq Z(\sum_{a\le Z}\frac{1}{a})^3\ll Z\log^3(2Z),
$$
orthogonality gives
\begin{align*}
\int_{\mathbb T}\left|\sum_{t\le Y}e(\alpha t^2)\right|^4\,\mathrm{d}\alpha
&\leq\sum_{m\le 2Y^2}r_2(m)^2\\&\ll Y^2\log^3(2Y).
\end{align*}
The same estimate holds for arbitrary coefficients of
modulus at most $1$.
On a dyadic interval $M<t\leq2M$, we get $\gamma t^{\gamma-1}\log t=O_\gamma(M^{\gamma-1}\log(2M))$.
Summing over dyadic intervals, we obtain
$$
\|T_\gamma(\alpha;Y)\|_4
\ll_\gamma Y^{\gamma-1/2}\log^2(2Y).
$$
On the other hand, the trivial estimate gives
$$
\|T_\gamma(\alpha;Y)\|_\infty\ll_\gamma Y^\gamma\log^2(2Y).
$$
Interpolating these two bounds, we have, for every fixed
$r\geq4$,
\begin{equation}\label{6.4}
\|T_\gamma(\alpha;Y)\|_r\leq\|T_\gamma(\alpha;Y)\|_{\infty}^{1-\frac{4}{r}}
\|T_\gamma(\alpha;Y)\|_4^{\frac{4}{r}}\ll_{\gamma,r}
Y^{\gamma-2/r}\log^2(2Y).
\end{equation}
We now apply the circle method. Let
$P=L^K$, where $K$ is sufficiently large, and define
the major arcs by
$$\mathfrak{M}(q,a)=\left\{\alpha\in\mathds{T}:\left|\alpha-\frac aq\right|\leq\frac{2P}{X^2}\right\},\qquad q\leq P,\quad (a,q)=1.$$
Put
$$\mathfrak{M}=\bigcup_{q\leq P}\bigcup_{(a,q)=1}\mathfrak{M}(q,a),\qquad\mathfrak{m}=\mathds{T}\setminus\mathfrak{M}.$$
For sufficiently large $X$, these major arcs are
pairwise disjoint.\\
For $\alpha\in\mathfrak{m}$, Dirichlet's approximation
theorem gives a reduced fraction $a/q$ such that
$$P<q\leq X^2/P,\qquad\left|\alpha-\frac aq\right|\leq\frac{2P}{qX^2}.$$
In particular, $|\alpha-a/q|X^2\leq2$.\\
By Hua's estimate \cite[Theorem 10]{Hua1965} or Zhao's estimate \cite[Lemma~4.5]{Zhao}, for any fixed $D>0$, we use the classical estimate for prime exponential sums
$$\sum_{p\leq t}e(ap^2/q)\ll_D t(\log t)^{-D},$$
valid when
$$(\log t)^\sigma\leq q\leq t^2(\log t)^{-\sigma},\qquad (a,q)=1,$$
where $\sigma$ depends on $D$.
Given $D_0>0$, choose $B_0$ sufficiently large and put $Z=XL^{-B_0}$. We split the sum $T_{\gamma_i}(\alpha;X)$ at $Z$ into two parts:
$$
T_{\gamma_i}(\alpha;X)=\gamma\sum_{p\leq Z}p^{\gamma-1}\log p\,e(\alpha p^2)+\gamma\sum_{Z<p\leq X}p^{\gamma-1}\log p\,e(\alpha p^2).
$$
We can choose $D>D_0+3$ and $B_0$ such that $B_0\min_i\gamma_i>D_0+3$, and then take $K>2B_0+\sigma(D)+2$. Applying the trivial estimate to the first sum and Abel summation to the second, we obtain
\begin{equation}\label{6.6}
\sup_{\alpha\in\mathfrak m}
|T_{\gamma_i}(\alpha;X)|
\ll X^{\gamma_i}L^{-D_0}.
\end{equation}
Taking $D_0$ sufficiently large and applying
H\"older's inequality with $s-1$ factors, we obtain
\begin{align}\label{6.7}
&\int_{\mathfrak{m}}\left|\prod_{i=1}^sT_{\gamma_i}(\alpha;X)\right|\,\mathrm{d}\alpha\notag\\
&\ll X^{\gamma_1}L^{-D_0}\prod_{i=2}^s\|T_{\gamma_i}(\cdot;X)\|_{s-1}\notag\\
&\ll X^{G-2}L^{-D_0+2(s-1)}\notag\\
&\ll X^{G-2}L^{-A}.
\end{align}
Thus the minor-arc contribution is negligible.\\
We now turn to the major arcs. Let
$\alpha=a/q+\beta\in\mathfrak M(q,a)$ and put $Z=X^{1/2}$.
By the Siegel--Walfisz theorem \cite{Da}, for any fixed $D_2>0$,
we have
$$\sum_{\substack{p\leq t\\p\equiv u\pmod q}}\log p=\frac{t}{\varphi(q)}+O(tL^{-D_2}),$$
uniformly for $Z\leq t\leq X$, $q\leq P$ and $(u,q)=1$.
Splitting the sum into residue classes modulo $q$
and then splitting the inner sum at $Z$, we estimate
the first sum trivially and apply partial summation
to the second. Since $|\beta|X^2\leq 2P$, we obtain
\begin{align*}
T_{\gamma_i}(a/q+\beta;X)
={}&\frac{C(q,a)}{\varphi(q)}t_{\gamma_i}(\beta)\\
&+O\left(X^{\gamma_i}P^2L^{-D_2}
+X^{\gamma_i/2}L+\log q\right).
\end{align*}
Taking $D_2>D_1+2K$, we deduce that
\begin{equation}\label{6.8}
T_{\gamma_i}(a/q+\beta;X)
=\frac{C(q,a)}{\varphi(q)}t_{\gamma_i}(\beta)
+O(X^{\gamma_i}L^{-D_1}).
\end{equation}
Since $\operatorname{meas}(\mathfrak{M})\ll P^3X^{-2}$,
substituting \eqref{6.8} and taking
$D_1>A+3K$, we obtain
\begin{align}
&\int_{\mathfrak{M}}\prod_{i=1}^s
T_{\gamma_i}(\alpha;X)e(-n\alpha)\mathrm{d}\alpha
\notag\\
&=\mathfrak{S}(n;P)\int_{|\beta|\leq 2P/X^2}
\prod_{i=1}^st_{\gamma_i}(\beta)e(-n\beta)\mathrm{d}\beta
+O(X^{G-2}L^{-A}),
\label{6.9}
\end{align}
where $\mathfrak{S}(n;P)$ denotes the singular series
truncated at $q\leq P$.
The standard estimate for quadratic Gauss sums,
together with $s\geq5$, gives
\begin{equation}\label{6.10}
|\mathfrak{S}(n;P)-\mathfrak{S}(n)|\leq\sum_{q>P}\varphi(q)^{-s}\sum_{\substack{a\pmod q\\(a,q)=1}}|C(q,a)|^s\ll\sum_{q>P}q^{-s+s\epsilon}q^{1+\frac{1}{2}s+s\epsilon}\ll P^{-1/4}.
\end{equation}
We first make the substitution $u=t^2$. For $X^2|\beta|\leq1$, we use the trivial bound. Otherwise, making the further substitution $v=|\beta|u$, splitting the resulting integral at $v=1$, and applying integration by parts to the second integral, we obtain
\begin{equation}\label{6.11}
t_{\gamma_i}(\beta)
\ll X^{\gamma_i}(1+X^2|\beta|)^{-\gamma_i/2}.
\end{equation}
Since $G>2$, we have
$$\int_{|\beta|>2P/X^2}\prod_{i=1}^s|t_{\gamma_i}(\beta)|\mathrm{d}\beta\ll X^{G-2}P^{1-G/2}.$$
Thus, taking $K$ sufficiently large, we deduce that
\begin{align*}
&\int_{\mathfrak{M}}\prod_{i=1}^sT_{\gamma_i}(\alpha;X)e(-n\alpha)\mathrm{d}\alpha\\
&=\mathfrak{S}(n)\int_{\mathbb R}\prod_{i=1}^st_{\gamma_i}(\beta)e(-n\beta)\mathrm{d}\beta+O(X^{G-2}L^{-A}).
\end{align*}
Finally, by Fourier inversion and the Dirichlet integral formula, we obtain
\begin{align}
\int_{\mathds{R}}\prod_{i=1}^s t_{\gamma_i}(\beta)e(-n\beta)\mathrm{d}\beta
&=\frac{\prod_{i=1}^s\Gamma(1+\gamma_i/2)}{\Gamma(G/2)}n^{G/2-1}\notag\\
&=J(\gamma)n^{G/2-1}.\label{6.12}
\end{align}
Combining \eqref{6.7} and \eqref{6.9}-\eqref{6.12} , we obtain \eqref{6.2}.

We now remove the logarithmic weights to establish
\eqref{6.3}. Fix
$$0<\epsilon_0<\min_{1\leq i\leq s}(\gamma_i-1/2),$$
and let $\gamma^{(j)}$ be obtained from $\gamma$ by replacing
$\gamma_j$ with $\gamma_j-\epsilon_0$. Write
$$\omega(\mathbf{p})=\prod_{i=1}^s\gamma_i p_i^{\gamma_i-1}\log p_i.$$
Since $\log u\ll_{\epsilon_0}u^{\epsilon_0}$ for $u\geq1$, applying \eqref{6.2} to $\gamma^{(j)}$ and using \eqref{6.1}, we obtain
\begin{align}
&\sum_{p_1^2+\cdots+p_s^2=n}\omega(\mathbf{p})\log(X/p_j)\notag\\
&\ll X^{\epsilon_0}T_{\gamma^{(j)}}(n)\ll X^{\epsilon_0}X^{G-\epsilon_0-2}=X^{G-2}.\label{6.13}
\end{align}
Put $Y=X^{1/2}$. By orthogonality, H\"older's inequality
and \eqref{6.4}, the contribution to
$T_{\gamma}(n)$ from tuples with $\min_i p_i\leq Y$
is bounded by
\begin{align}
&\sum_{i=1}^s\|{T_{\gamma_i}(\alpha;Y)}\|_s\prod_{j\neq i}\|{T_{\gamma_j}(\alpha;X)}\|_s\notag\\
&\ll X^{G-2}L^{2s}\sum_{i=1}^s(Y/X)^{\gamma_i-2/s}\notag\\
&\ll X^{G-2-c}L^{2s},\label{6.14}
\end{align}
where $c=\frac12\min_i(\gamma_i-2/s)>0$.
The corresponding contribution to $U_{\gamma}(n)$ satisfies the same bound, since $\log p_i\geq\log 2$. Both contributions are therefore negligible. For the remaining tuples, put $x_i=L^{-1}\log(X/p_i)$, so that $0\leq x_i<1/2$.
We have
\begin{align*}
\prod_{i=1}^s\frac{1}{\log p_i}
&=L^{-s}\prod_{i=1}^s(1-x_i)^{-1}\\
&=L^{-s}
+O\left(L^{-s-1}\sum_{i=1}^s\log(X/p_i)\right).
\end{align*}
Multiplying by $\omega(\mathbf p)$, summing over these tuples and using \eqref{6.13}
and \eqref{6.14}, we obtain
\begin{equation}\label{6.15}
U_{\gamma}(n) =L^{-s}T_{\gamma}(n)+O(X^{G-2}L^{-s-1}).
\end{equation}
Substituting \eqref{6.2} with $A=1$ and using $L=\frac12\log n$, we obtain \eqref{6.3}.
\end{proof}

We next prove \eqref{1.15} and \eqref{1.16}.
For any fixed $\eta>0$ and $B>0$, we have
$n^{-\eta}\ll_{\eta,B}(\log n)^{-B}$.
Taking $\gamma_i=1$ for all $1\leq i\leq s$
in \eqref{6.2}, we obtain
$$R_0(n)=J_s\mathfrak{S}(n)n^{s/2-1}+O_A\left(n^{s/2-1}(\log n)^{-A}\right).$$
Combining this with \eqref{1.13}, we deduce that
$$R_{\gamma}(n)=J_s\mathfrak{S}(n)n^{s/2-1}+O_A\left(n^{s/2-1}(\log n)^{-A}\right),$$
which proves \eqref{1.16}.
Similarly, combining \eqref{1.14} and
\eqref{6.3}, we obtain
$$r_{\gamma}(n)=2^sJ(\gamma)\mathfrak{S}(n)\frac{n^{G/2-1}}{(\log n)^s}+O\left(\frac{n^{G/2-1}}{(\log n)^{s+1}}\right).$$
This establishes \eqref{1.16}.
When $\mathcal I=\varnothing$, the same conclusions
follow directly from \eqref{6.2} and \eqref{6.3}.

Finally, since $J(\gamma)>0$ and \eqref{6.1}, it follows that $r_{\gamma}(n)>0$ for all sufficiently large integers $n\equiv s\pmod{24}$. This completes the proof of Theorem \ref{T1.1}.

\section{Exceptional sets}

Throughout this section, we assume that $75/82<\gamma_i\leq1$ for all $i$ and
$\mathcal{I}\neq\varnothing$, without imposing the condition $H>1$. Retaining the notation in \eqref{1.9} and \eqref{1.10}, we put
\begin{equation}\label{7.1}
B_*=\min_{j\in\mathcal{I}}\sum_{i\neq j}c_i.
\end{equation}
Since $\gamma_i>75/82$ and $s\geq5$, we have
\begin{equation}\label{7.2}
B_*>\frac{61(s-1)}{328}
\geq\frac{61}{82}>\frac12.
\end{equation}

\begin{lemma}\label{T7.1}
Let $1<q\leq2$ satisfy
\begin{equation}\label{7.3}
\frac1q\leq B_*,\qquad p=\frac{q}{q-1}.
\end{equation}
For any fixed $0<\delta<d_*$ and $0<\tau<\delta/2$, the estimates \eqref{1.19} and \eqref{1.20} hold with at most
\begin{equation}\label{7.4}
O(N^{1-p\delta/2+p\tau})
\end{equation}
exceptions among $N<n\leq2N$. Moreover,
\begin{equation}\label{7.5}
\#\{N<n\leq2N:n\equiv s\pmod{24},
\ r_{\gamma}(n)=0\}
\ll_{\delta,q}N^{1-p\delta/2}.
\end{equation}
\end{lemma}
\begin{proof}
Choose $\delta<d<d_*$ and apply Lemma \ref{T2.2} with $d_{\gamma_i}=d$ for every $i\in\mathcal I$. Define
$$\mathcal{D}_X=\prod_{i=1}^s A_i-S^s,\qquad\mathcal{E}_X=\prod_{i=1}^s B_i-\prod_{i=1}^s V_i.$$
For each nonzero term in \eqref{5.7} indexed
by $j\in\mathcal I$, put
\[
h_j=\sum_{i\neq j}c_i,\qquad
r_i=\frac{qh_j}{c_i}\quad(i\ne j).
\]
By $\frac1q\leq B_*=\min_{j\in\mathcal{I}}h_j\leq h_j$, we have
$qh_j\geq1$, and hence
\[
r_i\geq\rho(\gamma_i),\qquad
\sum_{i\neq j}\frac1{r_i}=\frac1q.
\]
Taking the difference factor in $L^\infty$ and applying H\"older's inequality to the remaining factors, we deduce from Lemmas \ref{T2.2} and \ref{T5.1} that
\begin{align}
\|{\mathcal{D}_X}\|_q&\leq\sum_{j\in\mathcal{I}}\|D_jS^{j-1}\prod_{i>j}A_i\|_q
\leq\sum_{j\in\mathcal{I}}\|D_j\|_\infty\prod_{i<j}\|S\|_{r_i}\prod_{i>j}\|A_i\|_{r_i}
\ll X^{s-2/q-d+\varepsilon},
\label{7.6}\\
\|{\mathcal{E}_X}\|_q&\leq\sum_{j\in\mathcal{I}}\|E_j\prod_{i<j}V_i\prod_{i>j}B_i\|_q
\leq\sum_{j\in\mathcal{I}}\|E_j\|_\infty\prod_{i<j}\|V_i\|_{r_i}\prod_{i>j}\|B_i\|_{r_i}
\ll X^{G-2/q-d+\varepsilon},
\label{7.7}
\end{align}
where $\varepsilon>0$ is arbitrarily small.
For $N<n\leq2N$, take $X=\sqrt{2N}$, applying the
Hausdorff--Young inequality, \eqref{7.6},
we obtain
\begin{align}\label{7.8}
\sum_{N<n\leq2N}|R_{\gamma}(n)-R_0(n)|^p=\sum_{N<n\leq2N}|\widehat{\mathcal{D}}_X(n)|^p
\leq\|{\mathcal{D}_X}\|_q^p\ll N^{p(s/2-1/q-d/2)+\varepsilon}.
\end{align}
Similarly, by \eqref{7.7}, we have
\begin{align}\label{7.9}
\sum_{N<n\leq2N}|r_{\gamma}(n)-U_{\gamma}(n)|^p&\ll N^{p(G/2-1/q-d/2)+\varepsilon}.
\end{align}
Let $\mathcal Z_1$ and $\mathcal Z_2$ denote the sets
of integers $N<n\leq2N$ for which
\[
|R_{\gamma}(n)-R_0(n)|>N^{s/2-1-\tau}
\]
and
\[
|r_{\gamma}(n)-U_{\gamma}(n)|>N^{G/2-1-\tau},
\]
respectively. Since $p(1-1/q)=1$, applying the trivial estimate, \eqref{7.8} and \eqref{7.9}, we have
\begin{align*}
|\mathcal Z_1\cup\mathcal Z_2|
&\ll N^{1-pd/2+p\tau+\varepsilon}\\
&\ll N^{1-p\delta/2+p\tau},
\end{align*}
provided that $\varepsilon<p(d-\delta)/2$.
This proves \eqref{7.4}.\\
It remains to establish \eqref{7.5}.
Let
$$\mathcal Z_0=\{N<n\leq2N:n\equiv s\pmod{24},\ r_{\gamma}(n)=0\}.$$
For every $n\in\mathcal Z_0$, we have $R_{\gamma}(n)=0$.
On the other hand, by \eqref{6.1} and Theorem \ref{T6.1},
with $\gamma_i=1$ for all $i$, we have $R_0(n)\gg N^{s/2-1}$ for sufficiently large $N$.
Thus, by \eqref{7.8},
\begin{align*}
|\mathcal Z_0|
&\ll N^{-p(s/2-1)}
\sum_{n\in\mathcal Z_0}|R_{\gamma}(n)-R_0(n)|^p\\
&\ll N^{1-pd/2+\varepsilon}\\
&\ll N^{1-p\delta/2}.
\end{align*}
This completes the proof.
\end{proof}

We next prove Theorem \ref{T1.4}. By \eqref{7.2} and \eqref{7.3}, we may take
$q=p=2$ in Lemma \ref{T7.1}. Consequently, the estimates \eqref{1.19} and \eqref{1.20} hold outside an exceptional set of cardinality $O(N^{1-\delta+2\tau})$. The corresponding asymptotic formulae follow from Proposition \ref{T7.1}, \eqref{6.2}, \eqref{6.3}, \eqref{1.19} and \eqref{1.20}. Since $0<\delta<1$, summing \eqref{7.5} over dyadic intervals yields \eqref{1.21}.

\subsection*{Acknowledgements}
This work is supported by the National Natural Science Foundation of China (Grant Nos. 12571002, 12501007 and 12526407), Natural Science Foundation of Henan Province (Grant No. 252300421777), Young Elite Scientists Sponsorship Program by Henan Association for Science and Technology (Grant No. 2026HYTP001), High-level Talent Research Start-up Project Funding of Henan Academy of Sciences (Grant Nos. 241819033, 252019083 and 242019104) and High-level Achievement Award and Cultivation Project Funding of Henan Academy of Sciences (Grant Nos. 20262319007, 20262319001 and 20262319003).

\end{document}